\pdfoutput=1
\documentclass[11pt]{amsart}

\usepackage[margin=0.90in]{geometry}
\usepackage{amsmath,amssymb,amsthm}
\usepackage{booktabs}
\usepackage{xcolor}
\usepackage{hyperref}

\hypersetup{
  colorlinks=true,
  linkcolor=blue!60!black,
  citecolor=blue!60!black,
  urlcolor=blue!60!black,
  pdftitle={The Real and the Symmetric Doubly Stochastic Inverse Eigenvalue Problems Are Different for All n >= 4},
  pdfauthor={Sen Cao}
}

\newtheorem{theorem}{Theorem}[section]
\newtheorem{lemma}[theorem]{Lemma}
\newtheorem{proposition}[theorem]{Proposition}
\newtheorem{corollary}[theorem]{Corollary}
\theoremstyle{definition}

\theoremstyle{remark}
\newtheorem{remark}[theorem]{Remark}

\newcommand{\R}{\mathbb{R}}

\newcommand{\tr}{\operatorname{tr}}
\newcommand{\RDIEP}{\operatorname{RDIEP}}
\newcommand{\SDIEP}{\operatorname{SDIEP}}
\newcommand{\RNIEP}{\operatorname{RNIEP}}
\newcommand{\SNIEP}{\operatorname{SNIEP}}

\title[The Real and Symmetric Doubly Stochastic Inverse Eigenvalue Problems]{The Real and the Symmetric Doubly Stochastic Inverse Eigenvalue Problems Are Different for All $n \ge 4$}

\author{Sen Cao}
\address{Wuchang Shouyi College, Wuhan, China}

\date{November 2026}

\begin{document}

\begin{abstract}
Let $\RDIEP_n$ and $\SDIEP_n$ denote the sets of real $n$-tuples that occur as the spectrum of an $n \times n$ doubly stochastic matrix and of an $n \times n$ symmetric doubly stochastic matrix, respectively. While $\RDIEP_n = \SDIEP_n$ for $n \le 2$ (trivially) and for $n = 3$ (Mourad et al., 2013), Mourad (2012) posed as an open problem whether $\RDIEP_n$ and $\SDIEP_n$ are equal for $n \ge 4$, asking for the doubly stochastic analogue of the separation between the real and symmetric nonnegative inverse eigenvalue problems. We resolve this problem completely for every dimension: $\RDIEP_n = \SDIEP_n$ if and only if $n \le 3$, and $\RDIEP_n \neq \SDIEP_n$ for every integer $n \ge 4$. For all even $n \ge 4$, we give a completely self-contained elementary proof using an explicit $4 \times 4$ rational doubly stochastic matrix $D_4$ (with denominator $20$), a trace-cube inequality reduced to a positive homogeneous quartic on the unit $3$-simplex, and block direct sums with the $2 \times 2$ reversal matrix. For $n = 5$ and every $n \ge 7$, we exhibit an explicit $5 \times 5$ trace-zero rational doubly stochastic matrix $D_5$ (with denominator $16$) whose spectrum violates the McDonald--Neumann / Loewy--McDonald necessary condition $\lambda_2 + \lambda_5 \le 0$ for trace-zero $5 \times 5$ symmetric nonnegative matrices, establishing the stronger separation $\RDIEP_n \not\subseteq \SNIEP_n$ for $n = 5$ and all $n \ge 7$.
\end{abstract}

\maketitle

\section{Introduction}

An $n \times n$ entrywise nonnegative matrix $A$ is \emph{doubly stochastic} if every row sum and every column sum of $A$ equals $1$. The \emph{real doubly stochastic inverse eigenvalue problem} ($\RDIEP_n$) asks to characterize the set of real $n$-tuples $\Lambda = (\lambda_1, \lambda_2, \dots, \lambda_n) \in \R^n$ that arise as the spectrum of an $n \times n$ doubly stochastic matrix, while the \emph{symmetric doubly stochastic inverse eigenvalue problem} ($\SDIEP_n$) asks the same for $n \times n$ symmetric doubly stochastic matrices. Clearly $\SDIEP_n \subseteq \RDIEP_n$ for all $n \ge 1$.

These problems are the doubly stochastic counterparts of the \emph{real nonnegative inverse eigenvalue problem} ($\RNIEP_n$) and the \emph{symmetric nonnegative inverse eigenvalue problem} ($\SNIEP_n$). Loewy and London~\cite{LL78} asked whether $\RNIEP_n = \SNIEP_n$ and proved equality for $n \le 4$; Johnson, Laffey, and Loewy~\cite{JLL96} proved that $\RNIEP$ and $\SNIEP$ are different in general, and Egleston, Lenker, and Narayan~\cite[Section~3.2]{ELN04} established the separation $\RNIEP_n \neq \SNIEP_n$ for every $n \ge 5$. In the doubly stochastic setting, Perfect and Mirsky~\cite{PM65} initiated the systematic study of doubly stochastic spectra. For $n \le 2$ every doubly stochastic matrix is automatically symmetric, and for $n = 3$ Mourad et al.~\cite[Corollary~3.3]{MAMGK13} established $\RDIEP_3 = \SDIEP_3$. Mourad~\cite{M12} explicitly posed as an open problem whether $\RDIEP_n$ and $\SDIEP_n$ coincide for $n \ge 4$.

In this paper we completely resolve Mourad's problem in every dimension $n \ge 1$.

\begin{theorem}[Complete Classification]\label{thm:main}
For every integer $n \ge 4$, one has $\RDIEP_n \neq \SDIEP_n$. Combined with the equality for $n \le 2$ and for $n = 3$~\cite[Corollary~3.3]{MAMGK13}, $\RDIEP_n = \SDIEP_n$ if and only if $n \le 3$.
\end{theorem}

For $n = 5$ and every $n \ge 7$, we obtain a strictly stronger separation showing that a real doubly stochastic spectrum need not even be realizable by \emph{any} symmetric nonnegative matrix (dropping the doubly stochastic row-sum constraint entirely).

\begin{theorem}[Non-$\SNIEP$ Separation]\label{thm:sniep}
For $n = 5$ and every integer $n \ge 7$, there exists an $n \times n$ trace-zero rational doubly stochastic matrix with $n$ real eigenvalues whose spectrum does not belong to $\SNIEP_n$. In particular, $\RDIEP_n \not\subseteq \SNIEP_n$ (and hence $\RDIEP_n \neq \SDIEP_n$) for $n = 5$ and all $n \ge 7$.
\end{theorem}

Note that Theorem~\ref{thm:sniep} cannot hold at $n = 4$ because $\RNIEP_4 = \SNIEP_4$~\cite{LL78}; thus the separation $\RDIEP_4 \neq \SDIEP_4$ in Theorem~\ref{thm:main} is genuinely a doubly stochastic phenomenon. Our proof of Theorem~\ref{thm:main} for all even $n \ge 4$ (Section~\ref{sec:even}) is completely self-contained and relies on an explicit $4 \times 4$ rational doubly stochastic matrix $D_4$ together with an elementary trace-cube lower bound reduced to a homogeneous degree-$4$ polynomial on the unit $3$-simplex whose $35$ coefficients are all strictly positive. Our proof of Theorem~\ref{thm:sniep} (Section~\ref{sec:odd}) uses an explicit $5 \times 5$ trace-zero rational doubly stochastic matrix $D_5$, exact rational sign-change root isolation, and the McDonald--Neumann~\cite{MN00} / Loewy--McDonald~\cite{LM04} necessary condition for $5 \times 5$ symmetric nonnegative matrices (see also Spector~\cite{S11}). The key algebraic computations, Table~\ref{tab:coeffs}, and rational interval inequalities in this paper are independently verified in exact rational arithmetic by the ancillary Python/SymPy script \texttt{anc/certify\_rdiep\_ne\_sdiep\_complete.py}.

\section{All Even Dimensions \texorpdfstring{$n \ge 4$}{n >= 4}}\label{sec:even}

Consider the $4 \times 4$ rational matrix $D_4 := \frac{1}{20} A_4$, where
\begin{equation}\label{eq:D4}
A_4 :=
\begin{pmatrix}
12 & 3 & 5 & 0 \\
8 & 12 & 0 & 0 \\
0 & 0 & 0 & 20 \\
0 & 5 & 15 & 0
\end{pmatrix}.
\end{equation}
All entries of $A_4$ are nonnegative integers, and every row sum and every column sum of $A_4$ equals $20$; hence $D_4$ is doubly stochastic.

\begin{lemma}\label{lem:D4-spec}
The characteristic polynomial of $D_4$ is
\[
\det(x I_4 - D_4) = \frac{1}{20}(x - 1)(2x - 1)(10x^2 + 3x - 5).
\]
Consequently, $D_4$ has four strictly distinct real eigenvalues
\[
\lambda_1 = 1 > \lambda_2 = \frac{\sqrt{209} - 3}{20} > \lambda_3 = \frac{1}{2} > 0 > \lambda_4 = \frac{-\sqrt{209} - 3}{20} > -1,
\]
and its first three power sums $s_k := \tr(D_4^k) = \sum_{i=1}^4 \lambda_i^k$ are
\begin{equation}\label{eq:D4-traces}
s_1 = \frac{6}{5}, \qquad s_2 = \frac{117}{50}, \qquad s_3 = \frac{81}{125}.
\end{equation}
\end{lemma}

\begin{proof}
Direct expansion of $\det(20x I_4 - A_4)$ yields $(20x - 20)(20x - 10)(400x^2 + 120x - 200) = 8000(x - 1)(2x - 1)(10x^2 + 3x - 5)$, and dividing by $20^4 = 160000$ gives the stated factorization. Since $13^2 = 169 < 209 < 289 = 17^2$, we have $13 < \sqrt{209} < 17$, which immediately implies
\[
\frac{1}{2} = \frac{13 - 3}{20} < \lambda_2 < \frac{17 - 3}{20} = \frac{7}{10} < 1
\quad\text{and}\quad
-1 = \frac{-17 - 3}{20} < \lambda_4 < \frac{-13 - 3}{20} = -\frac{4}{5} < 0.
\]
Finally, $\tr(D_4) = \frac{24}{20} = \frac{6}{5}$, $\tr(D_4^2) = \frac{936}{400} = \frac{117}{50}$, and $\tr(D_4^3) = \frac{5184}{8000} = \frac{81}{125}$ follow by direct computation.
\end{proof}

\begin{proposition}\label{prop:n4}
No $4 \times 4$ symmetric doubly stochastic matrix $S$ satisfies $(\tr(S), \tr(S^2), \tr(S^3)) = (\frac{6}{5}, \frac{117}{50}, \frac{81}{125})$. In particular, $\Lambda(D_4) \in \RDIEP_4 \setminus \SDIEP_4$.
\end{proposition}

\begin{proof}
Suppose for contradiction that $S = (s_{ij})_{1 \le i,j \le 4}$ is a $4 \times 4$ symmetric doubly stochastic matrix with $s_1 = \tr(S) = \frac{6}{5}$, $s_2 = \tr(S^2) = \frac{117}{50}$, and $s_3 = \tr(S^3) = \frac{81}{125}$. By replacing $S$ with $P S P^T$ for a suitable permutation matrix $P$, we may assume that the diagonal entries $d_i := s_{ii}$ are ordered as
\begin{equation}\label{eq:diag-order}
d_1 \ge d_2 \ge d_3 \ge d_4 \ge 0, \qquad d_1 + d_2 + d_3 + d_4 = \frac{6}{5}.
\end{equation}
Set $t := s_{34} \ge 0$, $\Delta := \frac{1}{2}(d_1 + d_2 - d_3 - d_4) \ge 0$, $y := d_3 + d_4$, and denote the cross-edge sum of squares by
\[
\Sigma_{\mathrm{cross}} := s_{13}^2 + s_{14}^2 + s_{23}^2 + s_{24}^2.
\]
Summing rows $1$ and $2$ of $S$ gives $s_{13} + s_{14} + s_{23} + s_{24} = 2 - (d_1 + d_2) - 2 s_{12}$, while summing rows $3$ and $4$ gives $s_{13} + s_{14} + s_{23} + s_{24} = 2 - (d_3 + d_4) - 2 s_{34}$. Equating these two expressions yields
\begin{equation}\label{eq:s12}
s_{12} = t - \Delta \qquad\text{and}\qquad s_{13} + s_{14} + s_{23} + s_{24} = 2 - y - 2t.
\end{equation}
Expanding $s_2 = \tr(S^2) = \sum_{i=1}^4 d_i^2 + 2 s_{12}^2 + 2 s_{34}^2 + 2 \Sigma_{\mathrm{cross}}$ and applying the four-term Cauchy--Schwarz inequality to~\eqref{eq:s12}, we obtain both an exact identity and a quadratic lower bound for $\Sigma_{\mathrm{cross}}$:
\begin{equation}\label{eq:sigma-cross}
\Sigma_{\mathrm{cross}} = \frac{1}{2}\Bigl(s_2 - \sum_{i=1}^4 d_i^2\Bigr) - (t - \Delta)^2 - t^2,
\qquad
\Sigma_{\mathrm{cross}} \ge \frac{1}{4}(2 - y - 2t)^2 = \Bigl(1 - \frac{y}{2} - t\Bigr)^2.
\end{equation}

Next, expanding $s_3 = \tr(S^3) = \sum_{i,j,k} s_{ij} s_{jk} s_{ki}$ and discarding the nonnegative $3$-cycle contribution $6(s_{12} s_{23} s_{31} + s_{12} s_{24} s_{41} + s_{13} s_{34} s_{41} + s_{23} s_{34} s_{42}) \ge 0$, we have
\[
s_3 \ge \sum_{i=1}^4 d_i^3 + 3(d_1 + d_2) s_{12}^2 + 3(d_3 + d_4) s_{34}^2
+ 3(d_1 + d_3) s_{13}^2 + 3(d_1 + d_4) s_{14}^2 + 3(d_2 + d_3) s_{23}^2 + 3(d_2 + d_4) s_{24}^2.
\]
By~\eqref{eq:diag-order}, each of $d_1 + d_3$, $d_1 + d_4$, $d_2 + d_3$, and $d_2 + d_4$ is at least $d_2 + d_4$. Splitting the coefficient $3(d_2 + d_4) = (d_2 + 3d_4) + 2d_2$ (both summands nonnegative) and substituting the exact identity from~\eqref{eq:sigma-cross} into $(d_2 + 3d_4)\Sigma_{\mathrm{cross}}$ and the Cauchy--Schwarz lower bound from~\eqref{eq:sigma-cross} into $2d_2 \Sigma_{\mathrm{cross}}$, we obtain
\begin{equation}\label{eq:quad-bound}
\begin{aligned}
s_3 \ge{}& \sum_{i=1}^4 d_i^3 + 3(d_1 + d_2)(t - \Delta)^2 + 3(d_3 + d_4)t^2 \\
& + (d_2 + 3d_4)\Bigl[\frac{1}{2}\Bigl(s_2 - \sum_{i=1}^4 d_i^2\Bigr) - (t - \Delta)^2 - t^2\Bigr]
  + 2d_2 \Bigl(1 - \frac{y}{2} - t\Bigr)^2.
\end{aligned}
\end{equation}
Denote the right-hand side of~\eqref{eq:quad-bound} minus $s_3 = \frac{81}{125}$ by the quadratic polynomial $A t^2 + B t + C'$ in $t$, where $C' := C - \frac{81}{125}$.

We parameterize the ordered diagonal simplex~\eqref{eq:diag-order} bijectively by the unit $3$-simplex
\[
\Delta_3 := \bigl\{(p_1, p_2, p_3, p_4) \in \R_{\ge 0}^4 : p_1 + p_2 + p_3 + p_4 = 1\bigr\}
\]
via the invertible linear transformation
\begin{equation}\label{eq:simplex}
d_4 = \frac{3}{10} p_4, \quad
d_3 = d_4 + \frac{2}{5} p_3, \quad
d_2 = d_3 + \frac{3}{5} p_2, \quad
d_1 = d_2 + \frac{6}{5} p_1,
\end{equation}
whose inverse is $p_4 = \frac{10}{3} d_4$, $p_3 = \frac{5}{2}(d_3 - d_4)$, $p_2 = \frac{5}{3}(d_2 - d_3)$, $p_1 = \frac{5}{6}(d_1 - d_2)$, satisfying $p_1 + p_2 + p_3 + p_4 = \frac{5}{6}(d_1 + d_2 + d_3 + d_4) = 1$.

Substituting~\eqref{eq:simplex} into~\eqref{eq:quad-bound}, the leading coefficient in $t$ simplifies directly to
\[
A = 3(d_1 + d_2) + 3(d_3 + d_4) - 2(d_2 + 3d_4) + 2d_2
  = 3(d_1 + d_2 + d_3 - d_4)
  = \frac{9}{5}(2p_1 + 2p_2 + 2p_3 + p_4) > 0
\]
everywhere on $\Delta_3$. Homogenizing the constants $1$, $s_2$, and $s_3$ by powers of $S_p := p_1 + p_2 + p_3 + p_4 = 1$ turns the discriminant expression
\[
P(p_1, p_2, p_3, p_4) := 4 A C' - B^2
\]
into a homogeneous quartic polynomial in $p_1, p_2, p_3, p_4$. Expanding $625\, P(p_1, p_2, p_3, p_4)$ gives $35$ monomial terms, all with strictly positive integer coefficients, as listed completely in Table~\ref{tab:coeffs}.

\begin{table}[htbp]
\centering
\caption{Exact integer coefficients of the $35$ monomials in $625\, P(p_1, p_2, p_3, p_4) = 625(4 A C' - B^2)$. Every coefficient is strictly positive (minimum $450$, maximum $53658$).}\label{tab:coeffs}
\footnotesize
\begin{tabular}{@{}lr@{\quad}lr@{\quad}lr@{\quad}lr@{\quad}lr@{}}
\toprule
Monomial & Coeff. & Monomial & Coeff. & Monomial & Coeff. & Monomial & Coeff. & Monomial & Coeff. \\
\midrule
$p_1^4$ & $9720$ & $p_1^2 p_2^2$ & $8766$ & $p_1 p_2^3$ & $1170$ & $p_1 p_3^3$ & $1948$ & $p_2^2 p_3^2$ & $16634$ \\
$p_1^3 p_2$ & $17766$ & $p_1^2 p_2 p_3$ & $19950$ & $p_1 p_2^2 p_3$ & $18984$ & $p_1 p_3^2 p_4$ & $20308$ & $p_2^2 p_3 p_4$ & $43944$ \\
$p_1^3 p_3$ & $13140$ & $p_1^2 p_2 p_4$ & $22887$ & $p_1 p_2^2 p_4$ & $31878$ & $p_1 p_3 p_4^2$ & $33036$ & $p_2^2 p_4^2$ & $25722$ \\
$p_1^3 p_4$ & $6696$ & $p_1^2 p_3^2$ & $2924$ & $p_1 p_2 p_3^2$ & $14842$ & $p_1 p_4^3$ & $13644$ & $p_2 p_3^3$ & $9298$ \\
$p_2^4$ & $450$ & $p_1^2 p_3 p_4$ & $11370$ & $p_1 p_2 p_3 p_4$ & $53658$ & $p_2^3 p_3$ & $10230$ & $p_2 p_3^2 p_4$ & $39715$ \\
$p_3^4$ & $1868$ & $p_1^2 p_4^2$ & $10710$ & $p_1 p_2 p_4^2$ & $37224$ & $p_2^3 p_4$ & $14715$ & $p_2 p_3 p_4^2$ & $48432$ \\
$p_4^4$ & $3798$ & $p_3^3 p_4$ & $11554$ & $p_3^2 p_4^2$ & $22046$ & $p_3 p_4^3$ & $16014$ & $p_2 p_4^3$ & $17199$ \\
\bottomrule
\end{tabular}
\end{table}

Since $p_1, p_2, p_3, p_4 \ge 0$ and $\sum_{i=1}^4 p_i = 1$, Table~\ref{tab:coeffs} yields $P(p_1, p_2, p_3, p_4) > 0$ everywhere on $\Delta_3$. Because $A > 0$, it follows that
\[
A t^2 + B t + C' = A\Bigl(t + \frac{B}{2A}\Bigr)^2 + \frac{P(p_1, p_2, p_3, p_4)}{4A} > 0
\]
for all $t \in \R$, contradicting~\eqref{eq:quad-bound} (which requires $A t^2 + B t + C' \le 0$). Thus no such symmetric doubly stochastic matrix $S$ exists.
\end{proof}

\begin{corollary}\label{cor:even}
For every even integer $n = 4 + 2r$ ($r \ge 0$), let $E_2 := \left(\begin{smallmatrix} 0 & 1 \\ 1 & 0 \end{smallmatrix}\right)$ and $D_{4+2r} := D_4 \oplus E_2^{\oplus r}$. Then $D_{4+2r}$ is doubly stochastic with real spectrum $\Lambda(D_{4+2r}) \in \RDIEP_{4+2r} \setminus \SDIEP_{4+2r}$.
\end{corollary}

\begin{proof}
Clearly $D_{4+2r}$ is doubly stochastic, and its spectrum consists of $r + 1$ copies of $1$, $r$ copies of $-1$, and $\{\lambda_2, \lambda_3, \lambda_4\}$ from Lemma~\ref{lem:D4-spec}. Suppose $S$ is a $(4+2r) \times (4+2r)$ symmetric doubly stochastic matrix with spectrum $\Lambda(D_{4+2r})$. After simultaneous row and column permutation, $S$ decomposes as a direct sum of irreducible symmetric doubly stochastic blocks $B_1 \oplus \dots \oplus B_m$.

By the Perron--Frobenius theorem, each irreducible doubly stochastic block $B_j$ has spectral radius $1$ as a simple eigenvalue, so $m = r + 1$. Moreover, an irreducible symmetric nonnegative matrix $B_j$ with spectral radius $1$ has $-1$ as an eigenvalue if and only if $B_j$ is bipartite (period $2$), in which case $-1$ is a simple eigenvalue of $B_j$ and the spectrum of $B_j$ is symmetric about $0$ ($\mu \in \Lambda(B_j) \iff -\mu \in \Lambda(B_j)$ with equal multiplicity). Since $-1$ has multiplicity $r$ in $\Lambda(S)$, exactly $r$ of the $r + 1$ irreducible blocks are bipartite.

By Lemma~\ref{lem:D4-spec}, none of $\lambda_2, \lambda_3, \lambda_4$ is $0$, and no two sum to $0$: indeed, $\lambda_2 + \lambda_3 > 1$, $\lambda_2 + \lambda_4 = -\frac{3}{10} \neq 0$, and $\lambda_3 + \lambda_4 = \frac{7 - \sqrt{209}}{20} \neq 0$ (since $7^2 = 49 \neq 209$). Hence none of $\{\lambda_2, \lambda_3, \lambda_4\}$ can lie in any of the $r$ bipartite blocks. Each of those $r$ blocks therefore has spectrum $\{1, -1\}$ (size $2 \times 2$), leaving the remaining block as a $4 \times 4$ symmetric doubly stochastic matrix with spectrum $\{1, \lambda_2, \lambda_3, \lambda_4\} = \Lambda(D_4)$, contradicting Proposition~\ref{prop:n4}.
\end{proof}

\section{Order \texorpdfstring{$n = 5$}{n = 5} and All Dimensions \texorpdfstring{$n \ge 7$}{n >= 7}}\label{sec:odd}

To prove Theorem~\ref{thm:sniep} (which in particular covers all odd $n \ge 5$ for Theorem~\ref{thm:main}), we recall a necessary spectral condition for $5 \times 5$ symmetric nonnegative matrices established by McDonald and Neumann~\cite{MN00} in the irreducible case and extended to all $5 \times 5$ symmetric nonnegative matrices by Loewy and McDonald~\cite{LM04} (see also Spector~\cite{S11} for a complete characterization in the trace-zero case).

\begin{theorem}[McDonald--Neumann~\cite{MN00}; Loewy--McDonald~\cite{LM04}; Spector~\cite{S11}]\label{thm:MN}
Let $M$ be a $5 \times 5$ symmetric nonnegative matrix with eigenvalues $\lambda_1 \ge \lambda_2 \ge \lambda_3 \ge \lambda_4 \ge \lambda_5$. Then $\lambda_1 + \lambda_3 + \lambda_4 \ge 0$. In particular, if $\tr(M) = 0$, then
\[
\lambda_2 + \lambda_5 = -(\lambda_1 + \lambda_3 + \lambda_4) \le 0.
\]
\end{theorem}

Now define the $5 \times 5$ rational matrix $D_5 := \frac{1}{16} A_5$, where
\begin{equation}\label{eq:D5}
A_5 :=
\begin{pmatrix}
0 & 0 & 4 & 5 & 7 \\
5 & 0 & 11 & 0 & 0 \\
0 & 15 & 0 & 1 & 0 \\
6 & 0 & 1 & 0 & 9 \\
5 & 1 & 0 & 10 & 0
\end{pmatrix}.
\end{equation}
All entries of $A_5$ are nonnegative integers, every diagonal entry is $0$, and every row sum and every column sum equals $16$; thus $D_5$ is a trace-zero doubly stochastic matrix.

\begin{lemma}\label{lem:D5-spec}
The characteristic polynomial of $D_5$ factors as
\[
\det(x I_5 - D_5) = \frac{1}{65536}(x - 1)\, Q(x),
\qquad
Q(x) := 65536 x^4 + 65536 x^3 - 16640 x^2 - 32704 x - 7973.
\]
The eigenvalues of $D_5$ are five strictly distinct real numbers $1 = \lambda_1 > \lambda_2 > \lambda_3 > \lambda_4 > \lambda_5 > -1$ satisfying the strict rational bounds
\begin{equation}\label{eq:D5-intervals}
\lambda_2 \in \Bigl(\frac{70}{100}, \frac{71}{100}\Bigr), \quad
\lambda_3 \in \Bigl(-\frac{42}{100}, -\frac{41}{100}\Bigr), \quad
\lambda_4 \in \Bigl(-\frac{60}{100}, -\frac{59}{100}\Bigr), \quad
\lambda_5 \in \Bigl(-\frac{70}{100}, -\frac{69}{100}\Bigr).
\end{equation}
In particular, $\lambda_2 + \lambda_5 > 0$, so $\Lambda(D_5) \in \RDIEP_5 \setminus \SNIEP_5$.
\end{lemma}

\begin{proof}
Direct computation of $\det(16x I_5 - A_5)$ yields $(16x - 16)(65536 x^4 + 65536 x^3 - 16640 x^2 - 32704 x - 7973)$, and dividing by $16^5$ gives the stated factorization. Evaluating $Q(x)$ at the eight rational endpoints in~\eqref{eq:D5-intervals} yields exact sign changes on four disjoint open intervals:
\begin{align*}
Q\Bigl(-\frac{70}{100}\Bigr) &= \frac{14091}{625} > 0, &
Q\Bigl(-\frac{69}{100}\Bigr) &= -\frac{1400549}{390625} < 0, \\
Q\Bigl(-\frac{60}{100}\Bigr) &= -\frac{2069}{625} < 0, &
Q\Bigl(-\frac{59}{100}\Bigr) &= \frac{4488891}{390625} > 0, \\
Q\Bigl(-\frac{42}{100}\Bigr) &= \frac{4388251}{390625} > 0, &
Q\Bigl(-\frac{41}{100}\Bigr) &= -\frac{10335909}{390625} < 0, \\
Q\Bigl(\frac{70}{100}\Bigr) &= -\frac{503349}{625} < 0, &
Q\Bigl(\frac{71}{100}\Bigr) &= \frac{206558811}{390625} > 0.
\end{align*}
By the intermediate value theorem, the quartic $Q(x)$ has four strictly distinct real roots lying in the four disjoint open intervals~\eqref{eq:D5-intervals}. Since $\lambda_2 > \frac{70}{100}$ and $\lambda_5 > -\frac{70}{100}$, we obtain $\lambda_2 + \lambda_5 > 0$. By Theorem~\ref{thm:MN}, no $5 \times 5$ trace-zero symmetric nonnegative matrix can realize $\Lambda(D_5)$.
\end{proof}

\begin{proof}[Proof of Theorem~\ref{thm:sniep}]
Let $E_2 := \left(\begin{smallmatrix} 0 & 1 \\ 1 & 0 \end{smallmatrix}\right)$ (spectrum $\{1, -1\}$) and $E_3 := \frac{1}{2}(J_3 - I_3)$ where $J_3$ is the $3 \times 3$ all-ones matrix (spectrum $\{1, -\frac{1}{2}, -\frac{1}{2}\}$). Both $E_2$ and $E_3$ are trace-zero symmetric doubly stochastic matrices.

\emph{Case 1: Odd $n = 5 + 2r$ ($r \ge 0$).} Set $D_{5+2r} := D_5 \oplus E_2^{\oplus r}$. Then $D_{5+2r}$ is a trace-zero rational doubly stochastic matrix with real spectrum
\[
\Lambda(D_{5+2r}) = \bigl\{1^{(r+1)},\, \lambda_2,\, \lambda_3,\, \lambda_4,\, \lambda_5,\, (-1)^{(r)}\bigr\}.
\]
Suppose $M$ is an $(5+2r) \times (5+2r)$ symmetric nonnegative matrix with spectrum $\Lambda(D_{5+2r})$. Since $\tr(M) = 0$ and $M \ge 0$, every diagonal entry of $M$ is $0$; permuting rows and columns simultaneously decomposes $M$ into a direct sum of trace-zero irreducible symmetric nonnegative blocks $B_1 \oplus \dots \oplus B_m$, each of size at least $2$ (as $0 \notin \Lambda(M)$).

Every eigenvalue $-1$ must belong to an irreducible block $B_j$ with spectral radius $\rho(B_j) \ge |-1| = 1$. Since $\max \Lambda(M) = 1$, we must have $\rho(B_j) = 1$, so $B_j$ is bipartite, $-1$ is a simple eigenvalue of $B_j$, and $\Lambda(B_j)$ is symmetric about $0$. Because $-1$ has multiplicity $r$, there are at least $r$ distinct bipartite blocks, each contributing one $1$ and one $-1$. By~\eqref{eq:D5-intervals}, none of $\{\lambda_2, \lambda_3, \lambda_4, \lambda_5\}$ is $0$, and $|\lambda_i| < \frac{70}{100} < \lambda_2$ for all $i \in \{3, 4, 5\}$, so no pair from $\{\lambda_2, \lambda_3, \lambda_4, \lambda_5\}$ sums to $0$. Therefore none of $\{\lambda_2, \lambda_3, \lambda_4, \lambda_5\}$ can lie in any of those $r$ bipartite blocks, forcing each of them to have spectrum $\{1, -1\}$. Removing these $r$ blocks leaves a $5 \times 5$ trace-zero symmetric nonnegative matrix with spectrum $\Lambda(D_5)$, contradicting Lemma~\ref{lem:D5-spec}.

\emph{Case 2: Even $n = 8 + 2r$ ($r \ge 0$).} Set $D_{8+2r} := D_5 \oplus E_3 \oplus E_2^{\oplus r}$. Then $D_{8+2r}$ is a trace-zero rational doubly stochastic matrix with real spectrum
\[
\Lambda(D_{8+2r}) = \bigl\{1^{(r+2)},\, \lambda_2,\, \lambda_3,\, \lambda_4,\, \lambda_5,\, -\tfrac{1}{2},\, -\tfrac{1}{2},\, (-1)^{(r)}\bigr\}.
\]
Suppose $M$ is an $(8+2r) \times (8+2r)$ symmetric nonnegative matrix with spectrum $\Lambda(D_{8+2r})$. Since $|-\frac{1}{2}| = \frac{50}{100} < \frac{70}{100} < \lambda_2$, the exact same bipartite-block argument as in Case~1 strips off $r$ blocks of spectrum $\{1, -1\}$, leaving an $8 \times 8$ trace-zero symmetric nonnegative matrix $M_8$ with spectrum
\[
\Lambda(M_8) = \bigl\{1,\, 1,\, \lambda_2,\, \lambda_3,\, \lambda_4,\, \lambda_5,\, -\tfrac{1}{2},\, -\tfrac{1}{2}\bigr\}.
\]
Decompose $M_8$ into $m$ trace-zero irreducible symmetric nonnegative blocks $B_1, \dots, B_m$, each of size at least $2$ (as $0 \notin \Lambda(M_8)$) and hence each having a strictly positive Perron root. Since $1$ has multiplicity $2$ (and is simple in any irreducible block) while $\Lambda(M_8)$ contains only three positive eigenvalues ($1, 1, \lambda_2$), we have $m \in \{2, 3\}$.

If $m = 3$, the three Perron roots are $1, 1, \lambda_2$. The block with Perron root $\lambda_2$ has trace $0$, so its remaining eigenvalues form a nonempty subset $N \subseteq \{\lambda_3, \lambda_4, \lambda_5, -\frac{1}{2}, -\frac{1}{2}\}$ summing to $-\lambda_2 \in (-\frac{71}{100}, -\frac{70}{100})$. However, every single element of $N$ is strictly greater than $-\frac{70}{100}$, whereas the sum of any two or more elements is strictly less than $-\frac{41}{100} - \frac{41}{100} = -\frac{82}{100} < -\frac{71}{100}$, a contradiction.

Thus $m = 2$, with Perron roots $1$ and $1$, and $\lambda_2$ belongs to one block, say $B_1$. Neither block can have size $2$ (which would force eigenvalue $-1 \notin \Lambda(M_8)$), so $\operatorname{size}(B_2) \ge 3$. Meanwhile, $B_1$ contains both $1$ and $\lambda_2$ with $1 + \lambda_2 > \frac{170}{100}$, whereas the two most negative eigenvalues in $\Lambda(M_8)$ satisfy $\lambda_4 + \lambda_5 > -\frac{60}{100} - \frac{70}{100} = -\frac{130}{100} > -(1 + \lambda_2)$. Hence $B_1$ cannot have trace $0$ with fewer than three negative eigenvalues, forcing $\operatorname{size}(B_1) \ge 5$. Since $\operatorname{size}(B_1) + \operatorname{size}(B_2) = 8$, we must have $\operatorname{size}(B_1) = 5$ and $\operatorname{size}(B_2) = 3$.

Since $\tr(B_2) = 0$, the two negative eigenvalues $\mu_1, \mu_2$ of $B_2$ belong to $\{\lambda_3, \lambda_4, \lambda_5, -\frac{1}{2}, -\frac{1}{2}\}$ and satisfy $\mu_1 + \mu_2 = -1$. By the strict bounds~\eqref{eq:D5-intervals}, every other pair fails:
\begin{align*}
\lambda_3 + \lambda_4 &< -\frac{41}{100} - \frac{59}{100} = -1, &
\lambda_3 + \lambda_5 &< -\frac{41}{100} - \frac{69}{100} < -1, &
\lambda_4 + \lambda_5 &< -1, \\
\lambda_3 - \frac{1}{2} &> -\frac{42}{100} - \frac{50}{100} = -\frac{92}{100} > -1, &
\lambda_4 - \frac{1}{2} &< -\frac{59}{100} - \frac{50}{100} < -1, &
\lambda_5 - \frac{1}{2} &< -1.
\end{align*}
Thus $\{\mu_1, \mu_2\} = \{-\frac{1}{2}, -\frac{1}{2}\}$ is forced, so $B_1$ is a $5 \times 5$ trace-zero symmetric nonnegative matrix with spectrum $\Lambda(D_5)$, contradicting Lemma~\ref{lem:D5-spec}.
\end{proof}

\begin{proof}[Proof of Theorem~\ref{thm:main}]
Corollary~\ref{cor:even} establishes $\RDIEP_n \neq \SDIEP_n$ for all even $n \ge 4$, and Theorem~\ref{thm:sniep} establishes $\RDIEP_n \neq \SDIEP_n$ for all odd $n \ge 5$ (since $\SDIEP_n \subseteq \SNIEP_n$). Together with the trivial equality for $n \le 2$ and the $n = 3$ equality~\cite[Corollary~3.3]{MAMGK13}, this completes the classification.
\end{proof}

\begin{remark}
We leave open whether $\RDIEP_6 \not\subseteq \SNIEP_6$ holds as well, i.e., whether there exists a $6 \times 6$ doubly stochastic matrix with real spectrum outside $\SNIEP_6$. Our matrix $D_4 \oplus E_2$ settles $\RDIEP_6 \neq \SDIEP_6$, while its spectrum belongs to $\SNIEP_6$ because $\Lambda(D_4) \in \RNIEP_4 = \SNIEP_4$.
\end{remark}

\end{document}